\documentclass[12pt]{article}
\usepackage{graphicx}
\usepackage{amsmath, amsthm, amssymb, mathtools}
\usepackage{hyperref}
\usepackage{epigraph}
\usepackage{todonotes}
\usepackage{enumerate}
\usepackage{tikz-cd}

\newcommand{\N}{\mathbb{N}}

\newcommand{\Aut}{\mathrm{Aut}}
\newcommand{\inv}{^{-1}}

\newtheorem{theorem}{Theorem}[section]
\newtheorem{lemma}[theorem]{Lemma}
\newtheorem{proposition}[theorem]{Proposition}

\newtheorem{fact}[theorem]{Fact}

\theoremstyle{remark}
\newtheorem{remark}[theorem]{Remark}

\newcommand{\Addresses}{{
			\bigskip
			\footnotesize
			\noindent C.~Jahel, \textsc{American University of Beirut, Beirut, Lebanon}\par\nopagebreak\noindent
			\textit{E-mail address: }\texttt{cj21@aub.edu.lb}
			
			\medskip
			
			\noindent M.~Joseph, \textsc{Université Paris-Cité, Institut de Mathématiques de Jussieu-Paris Rive Gauche, Place Aurélie Nemours, 75013 Paris (France)}\par\nopagebreak\noindent
			\textit{E-mail address: }\texttt{joseph@imj-prg.fr}
	
			\medskip
			
			\noindent E.~Roy, \textsc{Laboratoire Analyse Géométrie et Applications, Université Sorbonne-Paris-Nord, Institut Galilée, 99 avenue
Jean-Baptiste Clément, 93430 Villetaneuse, France }\par\nopagebreak\noindent
			\textit{E-mail address: }\texttt{roy@math.univ-paris13.fr}	
	}}

\title{Some maximal compact subgroups of $\Aut(X,\mu)$ and $\Aut(X,[\mu])$}
 
\author{Colin Jahel, Matthieu Joseph, Emmanuel Roy}
\date{}

\begin{document}

\maketitle
\begin{abstract}
    We provide two non-isomorphic examples of maximal compact subgroups of the automorphism group of a standard atomless probability space and its non-singular counterpart.
\end{abstract}

\section{Introduction}
Maximal compact subgroups hold an important role in the study of topological groups. A theorem of Malcev and Iwasawa asserts that every locally compact connected group admits a maximal compact group, which is moreover unique up to conjugacy \cite{Malcev,Iwasawa}. The picture is much less clear for Polish non-locally compact groups. Some of them admit maximal compact subgroups, such as $\mathrm{Homeo}(\mathbb{S}^1)$  and $\mathrm{Homeo}(\mathbb{S}^2)$; there even is a unique maximal compact subgroup up to conjugacy in those two cases (see Theorem \ref{thm.compactmaxHomeo} which adapts \cite{Ghys, deKer}). Some of them do not admit a maximal compact subgroup, such as the unitary group of a separable Hilbert space (Proposition \ref{prop.U(H)}) or the homeomorphism of the Cantor space (Proposition \ref{prop.HomeoCantor}). In this article, it is our attempt to start the study of the maximal compact subgroups of the Polish groups $\mathrm{Aut}(X,\mu)$ and $\mathrm{Aut}(X,[\mu])$. Recall that if $G$ is a topological group, a subgroup $K\leq G$ is \emph{maximal compact} if it is compact and not strictly contained in another compact subgroup of $G$. Let us briefly describe the two Polish groups under consideration here.
\begin{itemize}
    \item $\mathrm{Aut}(X,\mu)$ is the group of all measure-preserving bimeasurable bijections of a standard atomless probability space $(X,\mu)$, where two such bijections are identified if they coincide on a conull set. Since any two standard atomless probability spaces are isomorphic, we will inconsequentially use such concrete spaces when needed. The topology on $\Aut(X,\mu)$ is the weak topology, which is the initial topology associated with the maps $T\in\Aut(X,\mu)\longmapsto \mu(T(A)\triangle B)\in\mathbb{R}$ for $A,B\subseteq X$ Borel. 
    \item $\Aut(X,[\mu])$ is the group of all bimeasurable bijections of a standard probability space $(X,\mu)$ that preserve the measure-class. Again, two such bijections are identified if they are equal up to a null set. This group is endowed with the initial topology associated with the maps $T\in\mathrm{Aut}(X,[\mu])\mapsto \mu(T(A)\triangle B)\in\mathbb{R}$ for $A,B\subseteq X$ Borel and $T\in\Aut(X,[\mu])\longmapsto d(\mu\circ T)/d\mu\in \mathrm{L}^1(X,\mu)$.
\end{itemize}

 Note that the inclusion $\mathrm{Aut}(X,\mu)\to\mathrm{Aut}(X,[\mu])$ is a topological embedding. Recall that both $\mathrm{Aut}(X,\mu)$ and $\mathrm{Aut}(X,[\mu])$ have a unique Polish group topology, namely the one described above \cite{Kallman, FLM}. 
 The following result provides two examples of maximal compact subgroups of $\mathrm{Aut}(X,\mu)$ and $\mathrm{Aut}(X,[\mu])$.

\begin{theorem}\label{thm.examplescompactmax}
    Let $\mathbb{S}^n$ be the sphere of dimension $n$, and $\mathrm{Leb}$ be its Lebesgue probability measure. Then for $n\in\{1,2\}$, the group given by the natural action of the orthogonal group $\mathcal{O}_{n+1}$ on $\mathbb{S}^n$ is maximal compact in both $\mathrm{Aut}(\mathbb{S}^n,\mathrm{Leb})$ and $\mathrm{Aut}(\mathbb{S}^n,[\mathrm{Leb}])$.
\end{theorem}
In particular, in $\mathrm{Aut}(X,\mu)$ and $\mathrm{Aut}(X,[\mu])$,  maximal compact subgroups are not unique up to conjugacy. The existence of maximal compact subgroups somehow surprised the authors since both $\mathrm{Aut}(X,\mu)$ and $\mathrm{Aut}(X,[\mu])$ are Lévy groups \cite[Thm.~4.2 and 6.1]{GiordanoPestov}, that is, they admit an increasing sequence of compact subgroups whose union is dense and which ``concentrate the measure" in the sense of Lévy.

Theorem \ref{thm.examplescompactmax} relies on a general method to provide maximal compact subgroups of $\mathrm{Aut}(X,\mu)$ and $\mathrm{Aut}(X,[\mu])$, which is explained in the theorem below. For a compact Polish space $X$, we denote by $\mathrm{Homeo}(X)$ the group of all homeomorphisms of $X$. This is a Polish group with the compact-open topology. For a fully supported Borel probability measure $\mu$ on $X$, we denote by $\mathrm{Homeo}(X,\mu)$ the closed subgroup of $\mathrm{Homeo}(X)$ consisting of measure-preserving homeomorphisms of $X$. Clearly, the group homomorphism $\mathrm{Homeo}(X,\mu)\to\mathrm{Aut}(X,\mu)$ that sends an element to its class is continuous and injective. 

\begin{theorem}\label{thm.changingcompactmax}
    Let $K$ be a compact Polish group, $X$ be a compact homogeneous $K$-space and $\mu$ be its Haar probability measure. Then the following are equivalent
    \begin{enumerate}[(i)]
        \item\label{item.compactmaxHomeo}  K is a maximal compact subgroup of $\mathrm{Homeo}(X)$,
        \item\label{item.compactmaxHomeomu} $K$ is a maximal compact subgroup of $\mathrm{Homeo}(X,\mu)$,
        \item\label{item.compactmaxAut} $K$ is a maximal compact subgroup of $\mathrm{Aut}(X,\mu)$,
        \item\label{item.compactmaxNS} $K$ is a maximal compact subgroup of $\mathrm{Aut}(X,[\mu])$.
    \end{enumerate}
\end{theorem}

The proof of Theorem \ref{thm.examplescompactmax} is now a direct consequence of Theorem \ref{thm.changingcompactmax} and the following result.

\begin{theorem}\label{thm.compactmaxHomeo}
    For $n\in\{1,2\}$, the group given by the natural action of $\mathcal{O}_{n+1}$ on $\mathbb{S}^n$ is a maximal compact subgroup of $\mathrm{Homeo}(\mathbb{S}^n)$. Moreover, every maximal compact subgroup of $\mathrm{Homeo}(\mathbb{S}^n)$ is conjugate to this one.
\end{theorem}

\begin{proof}
    Write $L$ for the subgroup of $\mathrm{Homeo}(\mathbb{S}^n)$ given by the natural action of $\mathcal{O}_{n+1}$. Clearly, as a topological group $L$ is isomorphic to $\mathcal{O}_{n+1}$. By \cite[Prop.~4.1]{Ghys} for $n=1$ and by \cite{deKer} for $n=2$ (see also \cite{Kolev} for a modern proof (in french)), any compact subgroup of $\mathrm{Homeo}(\mathbb{S}^n)$ is contained in some conjugate of $L$. So clearly, if one proves that $L$ is maximal compact, then the ``moreover'' part of the statement in the theorem holds.

    Fix $K\leq\mathrm{Homeo}(\mathbb{S}^n)$ a compact subgroup which contains $L$. Then there exists $g\in\mathrm{Homeo}(\mathbb{S}^n)$ such that 
    \[gLg\inv\subseteq gKg\inv\subseteq L.\] Clearly, the homomorphism $L\to L$, $f\mapsto gfg\inv$ is well defined, injective and continuous. 
    The conclusion now follows from the following general fact.
    \begin{fact}\label{fact.homomOrthogonal}
        For every $n\geq 1$, every injective, continuous homomorphism $\mathcal{O}_n\to\mathcal{O}_n$ is bijective.
    \end{fact}
    \begin{proof}[Proof of Fact \ref{fact.homomOrthogonal}]
       Let $\varphi:\mathcal{O}_n\to \mathcal{O}_n$ be an injective continuous homomorphism. By the domain invariance theorem, $\varphi$ is open. Thus $\varphi(\mathcal{SO}_n)$ is an open (thus closed) subgroup of $\mathcal{O}_n$. But clopen sets are unions of connected components, so $\mathcal{SO}_n\subseteq\varphi(\mathcal{SO}_n)$, as $\mathcal{SO}_n$ is the connected component of the identity. Since $[\mathcal{O}_n:\mathcal{SO}_n]=2$, we either get $\varphi(\mathcal{O}_n)=\mathcal{SO}_n$ or $\varphi(\mathcal{O}_n)=\mathcal{O}_n$. The former being impossible since this would yield a homeomorphism between $\mathcal{O}_n$, which is not connected and $\mathcal{SO}_n$, which is connected. Thus, $\varphi(\mathcal{O}_n)=\mathcal{O}_n$.
    \end{proof}
By applying the fact, we get $gLg\inv=L$ and finally $K=L$. That is, $L$ is maximal compact in $\mathrm{Homeo}(\mathbb{S}^n)$. 
\end{proof}

\begin{remark}
    For $n\geq 3$, it is unknown whether the group given by the natural action of  $\mathcal{O}_{n+1}$ on $\mathbb{S}^n$ is maximal compact in $\mathrm{Homeo}(\mathbb{S}^n)$ (equiv.~in $\mathrm{Aut}(\mathbb{S}^n,\mathrm{Leb})$ or in $\mathrm{Aut}(\mathbb{S}^n,[\mathrm{Leb}])$ by Theorem \ref{thm.changingcompactmax}). However, there are compact (even finite)  subgroups of $\mathrm{Homeo}(\mathbb{S}^3)$ that are not conjugate in $\mathrm{Homeo}(\mathbb{S}^3)$ to a subgroup of $\mathcal{O}_4$ \cite{Bing, MontgomeryZippin}.
\end{remark}

\paragraph{Acknowledgments.} M.J. would like to thank Christopher-Lloyd Simon for valuable conversations regarding the results of the present paper. The authors would like to thank François le Maître for pointing out that Theorem \ref{thm.compactmaxHomeo} was not written explicitly in the literature

\paragraph{Non-use of AI statement.} No AI was used in this paper. 

\section{Preliminaries}

Let $K$ be a compact Polish group. A \emph{compact homogeneous} $K$-space is a compact space $X$ together with a continuous action $K\times X\to X$ that
is transitive. A compact homogeneous $K$-space carries a unique $K$-invariant Borel probability measure on it: we refer to it as its Haar probability measure. 

Let $G$ be a Polish group and $(X,\mu)$ a standard probability space. A \emph{spatial action} of $G$ on $(X,\mu)$  is a Borel action $\alpha:G\times X\to X$ such that each $\alpha(g,-)$ preserves the measure $\mu$. A \emph{near action} of $G$ on $(X,\mu)$ is a Borel map $\beta: G\times X\to X$ such that 
\begin{itemize}
    \item for $\mu$-a.e.~$x\in X$, $\beta(e_G,x)=x$,
    \item for every $g,h\in G$, for $\mu$-a.e.~$x\in X$, $\beta(gh,x)=\beta(g,\beta(h,x))$,
    \item for every $g\in G$, the map $\beta(g,-)$ preserves the measure $\mu$. 
\end{itemize}
Beware that the map $\beta : G\times X\to X$ is not a group action in general. A near action of $G$ on $(X,\mu)$ induces a continuous homomorphism $G\to\mathrm{Aut}(X,\mu)$. Indeed, the properties of a near action yield a well defined Borel homomorphism $G\to\mathrm{Aut}(X,\mu)$, but Borel homomorphisms between Polish groups are continuous \cite[Thm.~9.10]{KechrisCDST1995}. Conversely, any continuous homomorphism to $\mathrm{Aut}(X,\mu)$ can be lifted to a near action, as stated in the following fact, see \cite[pp.~2-3]{GlasnerTsirelsonWeiss} and \cite[Prop.~2.13]{HLM} for proofs. 

\begin{fact}\label{fact.liftnearaction}
    Let $\varphi:G\to\mathrm{Aut}(X,\mu)$ be a continuous homomorphism. Then there exists a near action $\beta$ of $G$ on $(X,\mu)$ such that the associated continuous homomorphism $G\to\mathrm{Aut}(X,\mu)$ is exactly $\varphi$. Moreover, if $\beta_1$ and $\beta_2$ are two such near actions, then for every $g\in G$ and $\mu$-a.e.~$x\in X, \beta_1(g,x)=\beta_2(g,x)$ (in this case, one says that $\mathrm{id}_X$ is a boolean isomorphism between $\beta_1$ and $\beta_2$). 
\end{fact}

Clearly, any spatial action is a near action. Mackey's point realization theorem shows that any near action of a locally compact Polish group admits a spatial model, and that any two such spatial models coincide on an invariant set. 

\begin{theorem}[\cite{Mackey}]\label{thm.Mackey}
    Let $G$ be a locally compact Polish group and $(X,\mu)$ a standard probability space.
    \begin{enumerate}[(i)]
        \item\label{item.existencespatialmodel} Let $\beta$ be a near action of $G$ on $(X,\mu)$. Then there exists a spatial action $\alpha$ of $G$ on $(X,\mu)$ such that for every $g\in G$ and $\mu$-a.e.~$x\in X, \alpha(g,x)=\beta(g,x)$.
        \item\label{item.uniquespatialmodel} Let $\alpha_1,\alpha_2$ be two spatial actions of $G$ on $(X,\mu)$ such that for every $g\in G$, for $\mu$-a.e.~$x\in X, \alpha_1(g,x)=\alpha_2(g,x)$. Then there exists a conull subset $\tilde{X}\subseteq X$ such that for every $g\in G$ and every $x\in \tilde{X}$, we have $\alpha_1(g,x)=\alpha_2(g,x)\in\tilde{X}$ (in particular, $\tilde{X}$ is truly invariant for both actions).
    \end{enumerate}
\end{theorem}

\section{Proofs}

In this section, we identify, when needed, $\mathrm{Homeo}(X,\mu)$ with its image in $\mathrm{Aut}(X,\mu)$. We start by proving the following result. 

\begin{theorem}\label{thm.gettingcontinuity}
    Let $K$ be a compact Polish group, $X$ a compact homogeneous $K$-space, and $\mu$ its Haar probability measure. Let $K'$ be a compact subgroup of $\mathrm{Aut}(X,\mu)$ that contains $K$. Then $K'\leq\mathrm{Homeo}(X,\mu)$. 
\end{theorem}

\begin{proof}
    Write $(g,x)\mapsto gx$ for the action of $K$ on $X$. The inclusion $K'\leq\mathrm{Aut}(X,\mu)$ yields a near action $\beta$ of $K'$ on $(X,\mu)$. Since $K'$ contains $K$, we get by Fact \ref{fact.liftnearaction} that for every $g\in K$, for $\mu$-a.e.~$x\in X$, we have $\beta(g,x)=gx$. By Theorem \ref{thm.Mackey} (\ref{item.existencespatialmodel}), there exists a spatial action $\alpha$ of $K'$ on $(X,\mu)$ such that for every $g\in K'$ and $\mu$-a.e.~$x\in X, \alpha(g,x)=\beta(g,x)$. But the restriction $\alpha_{\upharpoonright K}$ of $\alpha$ to the subgroup $K$ is a spatial action of $K$ on $(X,\mu)$ which satisfies for every $g\in K$ and $\mu$-a.e.~$x\in X$, $\alpha_K(g,x)=\alpha(g,x)=\beta(g,x)=gx$.  Thus, by Theorem \ref{thm.Mackey} (\ref{item.uniquespatialmodel}), there exists a $K$-invariant conull subset $\tilde{X} \subseteq X$ such that for every $g\in K$ and every $x\in\tilde{X}, \alpha_K(g,x)=gx$. Since $X$ is a compact homogeneous $K$-space, $\tilde{X}=X$. Thus, we have proved that the restriction of $\alpha$ to $K$ is the $K$-action on the compact homogeneous $K$-space $X$. In particular, the $K'$-action $\alpha$ is transitive. 
    
    To conclude that $K'$ belongs to $\mathrm{Homeo}(X,\mu)$, it suffices to prove that $\alpha:K'\times X\to X$ is continuous. Fix $x_0\in X$ and let $L'=\{g\in K'\colon \alpha(g,x_0)=x_0\}$. Since stabilizers of Borel actions of Polish groups are closed \cite{Miller}, $L'$ is a closed subgroup of $K'$. Therefore, $K'/L'$ is a compact Polish space. Moreover, the $K'$-action on it is continuous. By transitivity of $\alpha$, the map $\varphi: K'/L'\to X$ given by $\varphi(gL')=\alpha(g,x_0)$ is a $K'$-equivariant bijection. Let us prove that $\varphi$ is a homeomorphism. Let $L=L'\cap K=\{g\in K\colon gx_0=x_0\}$.  
    Then $L$ is a closed subgroup of $K$, the space $K/L$ is compact Polish, and the map $\psi :K/L\to X$ given by $\psi(gL)=gx_0$ is a homeomorphism since the $K$-action on $X$ is continuous. Finally, let $\rho : K/L\to K'/L'$ be the map given by $\rho(gL)=gL'$. Clearly, $\rho$ is a continuous bijection. Since $K/L$ is compact and $K'/L'$ is Hausdorff (because $L'$ is closed in $K'$), $\rho$ is a homeomorphism. Finally, we have $\psi=\varphi\circ\rho$ since for all $g\in K$,
    \[\psi(gL)=gx_0=\alpha(g,x_0)=\varphi(gL')=\varphi\circ\rho(gL).\]
    Thus, $\varphi : K'/L'\to X$ is a $K'$-equivariant homeomorphism and therefore $\alpha :K'\times X\to X$ is a continuous action. 
\end{proof}

\begin{lemma}\label{lem.inAut}
    Let $K$ be a compact Polish group, $X$ a compact homogeneous $K$-space and $\mu$ its Haar probability measure. Let $K'$ be a compact subgroup of $\leq\mathrm{Aut}(X,[\mu])$ which contains $K$. Then $K'\leq\mathrm{Aut}(X,\mu)$. 
\end{lemma}

\begin{proof}
    Let $\lambda$ be the Haar probability measure on $K'$ and define the following Borel probability measure $\nu$ on $X$:
    \[\nu=\int_{K'}g_*\mu d\lambda(g).\]
    Clearly, $\nu$ is $K'$-invariant and therefore $K$-invariant. By unique ergodicity of $X$ (for the $K$-action), we deduce that $\mu=\nu$ and therefore $K'\leq\mathrm{Aut}(X,\mu)$.  
\end{proof}

The following result is crucial for comparing compact subgroups.

\begin{lemma}\label{lem.changingtopology}
    Let $G,H$ be Polish groups and $\varphi:G\to H$ be a continuous injective homomorphism. Let $L$ be a subgroup of $\varphi(G)$. Then $L$ is a compact subgroup of $H$ if and only if $\varphi^{-1}(L)$ is a compact subgroup of $G$. 
\end{lemma} 

\begin{proof}
    Let $K\coloneqq \varphi^{-1}(L)$. Clearly, if $K$ is compact, then $L=\varphi(K)$ is compact. 
    
    Conversely, assume that $L$ is a compact subgroup of $H$, which is contained in $\varphi(G)$. Since $L$ is closed in $H$ and $\varphi$ continuous, $K$ is a closed subgroup of $G$. Thus $K$ is a Polish group. The map $\varphi_{\upharpoonright K}:K\to L$ is a continuous (and thus Borel) bijection between Polish spaces. By Lusin-Souslin theorem \cite[Cor.~15.2]{KechrisCDST1995}, $(\varphi_{\upharpoonright K})^{-1}:L\to K$ is Borel. But a Borel homomorphism between two Polish group is continuous , see \cite[Thm.~9.10]{KechrisCDST1995}. Thus $(\varphi_{\upharpoonright K})^{-1}$ is continuous and finally, $\varphi_{\upharpoonright K}:K\to L$ is an isomorphism of topological groups. 
\end{proof}

\begin{proof}[Proof of Theorem \ref{thm.changingcompactmax}] The implication (\ref{item.compactmaxHomeo})$\Rightarrow$(\ref{item.compactmaxHomeomu}) is clear since $\mathrm{Homeo}(X,\mu)$ is closed in $\mathrm{Homeo}(X)$. For (\ref{item.compactmaxHomeomu})$\Rightarrow$(\ref{item.compactmaxHomeo}), take $K\leq\mathrm{Homeo}(X,\mu)$ maximal compact. Let $K'\leq\mathrm{Homeo}(X)$ be a compact subgroup containing $K$. Let $\nu$ be a Borel $K'$-invariant probability measure on $X$. Then $\nu$ is also $K$-invariant and by uniqueness, $\nu=\mu$. Thus $K'\leq\mathrm{Homeo}(X,\mu)$ and by assumption $K=K'$. 

The implications (\ref{item.compactmaxNS})$\Rightarrow$(\ref{item.compactmaxAut})$\Rightarrow$(\ref{item.compactmaxHomeomu}) are consequences of Lemma \ref{lem.changingtopology} since we recall that the natural maps $\mathrm{Homeo}(X,\mu)\to \mathrm{Aut}(X,\mu)$ and $\mathrm{Aut}(X,\mu)\to\mathrm\Aut(X,[\mu])$ are continuous homomorphisms between Polish groups.
    
    Let us prove (\ref{item.compactmaxHomeomu})$\Rightarrow$(\ref{item.compactmaxNS}). Assume that $K$ is maximal compact in $\mathrm{Homeo}(X,\mu)$. By Lemma \ref{lem.changingtopology}, $K$ is also a compact subgroup of $\mathrm{Aut}(X,[\mu])$. Let $K'$ be a compact subgroup of $\mathrm{Aut}(X,[\mu])$ which contains $K$. By Lemma \ref{lem.inAut}, $K'$ is a compact subgroup of $\mathrm{Aut}(X,\mu)$. Now by Theorem \ref{thm.gettingcontinuity}, $K'$ is a compact subgroup of $\mathrm{Homeo}(X,\mu)$. Thus by assumption, $K=K'$. 
\end{proof}

\begin{remark}
Let $(Y,\nu)$ be a standard probability space. Then any maximal compact subgroup $K$ of $\mathrm{Aut}(Y,\nu)$ whose canonical action on $(Y,\nu)$ is ergodic can be realized as a maximal compact subgroup of $\mathrm{Homeo}(X)$ for some compact homogeneous $K$-space $X$. Here is the argument. Let $\alpha : K\times Y\to Y$ be the associated near action.
Then there exists a compact homogeneous $K$-space $X$ with $\mu$ its Haar probability measure, and a  bimeasurable, measure preserving bijection $\varphi : Y\to X$ such that for every $g\in K$ and $\nu$-a.e.~$y\in Y$, $\varphi(\alpha(g,y))=g\varphi(y)$, see e.g.~\cite[Lem.~3.23]{glasnerETVJ}. In particular, $K$ is maximal compact in $\mathrm{Aut}(Y,\nu)$ if and only if $K$ is maximal compact in $\mathrm{Aut}(X,\mu)$ if and only if $K$ is maximal compact in $\mathrm{Homeo}(X)$ by Theorem \ref{thm.changingcompactmax}.
\end{remark}

\section{Some examples where maximal compacity fails}

We conclude the paper with 
\begin{itemize}
    \item a case of compact subgroups of $\mathrm{Aut}(X,\mu)$ not being maximal (Propositions \ref{prop.leftaction}),
    \item examples of some classical large Polish groups having no maximal compact subgroups (Propositions \ref{prop.Sinfty}, \ref{prop.U(H)} and \ref{prop.HomeoCantor}).
\end{itemize} 
\begin{proposition}\label{prop.leftaction}
    Let $K$ be an infinite compact Polish group and $m$ its Haar measure. Then the subgroup of $\mathrm{Aut}(K,m)$ given by the action by left multiplication of $K$ on itself is not maximal compact.
\end{proposition}

\begin{proof}
    Denote by $L$ the subgroup of $\mathrm{Aut}(K,m)$ given by the action by left multiplication of $K$ on itself, by $R$ the subgroup of $\mathrm{Aut}(K,m)$ given by the action by right multiplication of $K$ on itself, and by $M$ the subgroup of $\mathrm{Aut}(K,m)$ given by the action by left/right multiplication of $K\times K$ on $K$. Clearly, $L,R$ and $M$ are compact and $M=\langle L,R\rangle$. Let us prove that $L$ is not maximal compact. 

    \begin{itemize}
        \item Assume first that $K$ is not abelian. Then $M$ is strictly larger than $L$ and is compact.
        \item Assume that $K$ is abelian but not a $2$-torsion group. Let $\varphi: K\to K, g\mapsto g\inv$ be the inverse map. Clearly, $\varphi$ preserves the Haar measure. Moreover, $\varphi$ is not the identity on a conull set, as otherwise, the Haar measure of the closed subgroup $\{g\in K\colon g^2=e\}$ would be one, which would mean that this subgroup is equal to $K$, a contradiction. Let $L'$ be the group generated by $L$ and $\varphi$. Notice that $\varphi L\varphi^{-1}=L$ and thus $L'=L\sqcup \varphi L$ is compact.  
        \item Assume finally that $K$ is a $2$-torsion abelian group. Since $K$ is compact Polish, it is isomorphic to $(\mathbb{Z}/2\mathbb{Z})^\N$ (by Pontryagin duality). But in this case, the group $\mathrm{Sym}(\{0,1,2\})\times(\mathbb{Z}/2\mathbb{Z})^{\{3,4,...\}}$ is a compact subgroup of $\mathrm{Aut}(K,m)$ that strictly contains $K$. \qedhere
    \end{itemize}
\end{proof}

Denote by $S_\infty$ the group of all permutations of $\N$. It is endowed with the pointwise convergence topology, which turns it into a Polish group. Note that this is the unique topology that makes it a Polish group \cite[Thm.~6.26]{KechrisRosendal}. 

\begin{proposition}\label{prop.Sinfty}
    The Polish group $S_\infty$ admits no maximal compact subgroup.  
\end{proposition}

\begin{proof}
Let $K\leq S_\infty$ be a compact subgroup. Then every orbit of $K$ on $\mathbb{N}$ is finite. That is, there exists a partition $A_1\sqcup A_2\sqcup \dots$ of $\N$ consisting of $K$-invariant non-empty finite subsets. Then $K\leq \prod_{n\in\N}\mathrm{Sym}(A_n)$. The group $\mathrm{Sym}(A_1\sqcup A_2)\times\prod_{n\geq 3}\mathrm{Sym}(A_n)$ is compact and strictly bigger than $K$.    
\end{proof}

For a separable Hilbert space $\mathcal{H}$, denote by $U(\mathcal{H})$ the group of all unitary operators on $\mathcal{H}$. It is endowed with the strong operator topology, which is the initial topology associated with the evaluation maps $T\in U(\mathcal{H})\mapsto T(\xi)$ for $\xi\in\mathcal{H}$. Again, it is the unique topology which makes it a Polish group \cite{atim}.  

\begin{proposition}\label{prop.U(H)}
    Let $\mathcal{H}$ be a separable Hilbert space. Then the Polish group $\mathcal{U}(\mathcal{H})$ admits no maximal compact subgroup.
\end{proposition}

\begin{proof}
    Let $K\leq\mathcal{U}(\mathcal{H})$ be a compact subgroup. By Peter-Weyl's theorem, there exists a countable set $I$ and a family $(\mathcal{H}_i)_{i\in I}$ of finite-dimensional linear subspaces of $\mathcal{H}$, which are $K$-invariant, such that $\mathcal{H}=\bigoplus_{i\in I}\mathcal{H}_i$ and $K$ is a subgroup of $\prod_{i\in I}\mathcal{U}(\mathcal{H}_i)$. Fix two distincts elements $j,l\in I$ and let $L\coloneqq\mathcal{U}(\mathcal{H}_i\oplus\mathcal{H}_j)\times\prod_{i\in I\setminus\{j,k\}}\mathcal{U}(\mathcal{H}_i)$. Then $L$ is a compact subgroup of $\mathcal{U}(\mathcal{H})$ which strictly contains $K$. 
\end{proof}

As in all the examples above, the compact open topology on the homeomorphism group of the Cantor space is the unique Polish group topology by \cite{RosendalSolecki}. 

\begin{proposition}\label{prop.HomeoCantor}
    Let $X$ be the Cantor space. Then the Polish group $\mathrm{Homeo}(X)$ admits no maximal compact subgroup. 
\end{proposition}

\begin{proof}
Let $K\leq\mathrm{Homeo}(X)$ be a compact subgroup. Clearly, we can assume that $K$ is non-trivial. Let $\delta:X\times X\to\mathbb{R}_+$ be any ultrametric compatible with the topology. Then $d:X\times X\to\mathbb{R}_+$ defined by $d(x,y)=\max\{\delta(gx,gy)\colon g\in K\}$ is a K-invariant ultrametric on $X$, which is compatible with the topology. Therefore, $K$ is a subgroup of the isometry group $\mathrm{Isom}(X,d)$, which is a compact subgroup of $\mathrm{Homeo}(X)$ by the Arzelà–Ascoli theorem. Fix a point $z\in X$ and $g\in K$ such that $gz\neq z$. By continuity, there exists $r>0$ such that the open balls $B_d(z,r)$ and $g(B_d(z,r))=B_d(gz,r)$ are disjoint. Fix $\varepsilon>0$ such that the ball $B_d(z,\varepsilon)$ is strictly contained in $B_d(z,r)$. Define $\tilde{d}\coloneqq\min(\varepsilon,d)$. Then $\tilde{d}$ is an ultrametric on $X$ and clearly $\mathrm{Isom}(X,d)\leq\mathrm{Isom}(X,\tilde{d})$, the latter being a compact subgroup of $\mathrm{Homeo}(X)$.   
Then it is a routine computation to check that the map $f:X\to X$ defined by 

\[f(x)=\left\{\begin{array}{cl}
    gx & \text{ if }x\in B_d(z,\varepsilon)  \\
    x & \text{ else}
\end{array}\right.\]
belongs to $\mathrm{Isom}(X,\tilde{d})$. However, $f$ does not belong to $\mathrm{Isom}(X,d)$, as any element of $\mathrm{Isom}(X,d)$ sending $z$ to $gz$ must send the ball $B_d(z,r)$ to $B_d(gz,r)$. 
\end{proof}

\bibliographystyle{alphaurl}
\bibliography{bib}

\Addresses

\end{document}